\documentclass[11pt]{article}
\usepackage{amsmath, latexsym, amsfonts, amssymb, amsthm, amscd}
\usepackage{mathtools} 
\usepackage[left=2cm, right=2cm, top=2.5cm, bottom=2.5cm]{geometry}
\usepackage{upquote} 
\usepackage{color}
\usepackage{setspace} 
\usepackage[labelfont=bf]{caption} 
\usepackage{stmaryrd} 
\usepackage{multicol} 
\usepackage[dvipsnames]{xcolor}
\usepackage[title]{appendix}
\usepackage{todonotes}

\usepackage[utf8]{inputenc}
\usepackage[T1]{fontenc}

\usepackage{kpfonts} 

\usepackage{dsfont} 

\usepackage[english]{babel} 

\usepackage{bm} 

\usepackage{enumitem} 

\usepackage{xcolor}
\definecolor{Maroon}{HTML}{ad2231}
\definecolor{webgreen}{HTML}{008000}
\usepackage{dsfont}
\usepackage{hyperref}
\hypersetup{colorlinks, breaklinks, urlcolor=Maroon, linkcolor=Maroon, citecolor=webgreen} 

\allowdisplaybreaks
\numberwithin{equation}{section}

\newtheorem{theorem}{Theorem}[section]
\newtheorem{lemma}[theorem]{Lemma}

\newtheorem{condition}[theorem]{Condition}

\theoremstyle{definition}

\newtheorem{remark}[theorem]{Remark}

\usepackage{todonotes}

\usepackage{chngcntr}
\usepackage{apptools}
\AtAppendix{\counterwithin{lemma}{section}}

\newcommand{\refT}[1]{Theorem~\ref{#1}}

\newcommand{\refCond}[1]{Condition~\ref{#1}}

\newcommand\kk{\kappa}

\newcommand\gth{\theta}

\newcommand\kktoo{\ensuremath{{\kk\to\infty}}}

\newcommand{\tend}{\longrightarrow}
\newcommand\dto{\overset{\mathrm{d}}{\tend}}

\newcommand\bn{{\mathbf{n}}}
\newcommand\bp{{\mathbf{p}}}
\newcommand\bnk{{\bn_\kk}}

\newcommand\bpnk{{\bp(\bnk)}}

\newcommand\bbNo{\mathbb{N}_0}

\newcommand\hw{\widehat{w}}
\newcommand\bw{{\mathbf{w}}}
\newcommand\hbw{\widehat{\bw}}

\begingroup
  \divide\count255 by 60
  \multiply\count255 by -60
  \advance\count255 by \time
  \ifnum \count255 < 10 \xdef\klockan{\the\count1.0\the\count255}
  \else\xdef\klockan{\the\count1.\the\count255}\fi
\endgroup

\begin{document}
\title{Local limits for random trees with given vertex degrees}
\author{Gabriel Berzunza Ojeda\footnote{ {\sc Department of Mathematical Sciences, University of Liverpool, United Kingdom.} E-mail: gabriel.berzunza-ojeda@liverpool.ac.uk 
}, \,\, \text{and} \, \, Paul Thévenin\footnote{ {\sc Univ Angers, CNRS, LAREMA, SFR MATHSTIC, F-49000 Angers, France.} E-mail: paul.thevenin@univ-angers.fr 
} 
}
\date{ }
\maketitle


\vspace{0.1in}

\begin{abstract} 
We prove the convergence in distribution of a uniformly random tree with given vertex degrees to a modified infinite Bienaymé-Galton-Watson (BGW) tree. As an application, we establish local limits for both looptrees of random plane trees with given vertex degrees and random bipartite planar maps with given face degrees. We also provide an alternative approach to establishing the well-known local limit for random simply generated trees (or conditioned BGW trees).
\end{abstract}



\section{Introduction and main results}\label{S:Intro}

In this paper, we study the \emph{local} limit of random plane trees with given vertex statistics and its application to the study of local limits of other combinatorial objects--namely, \emph{looptrees} of random plane trees with given vertex statistics and random bipartite \emph{planar maps} with given face degrees.

Let $\mathbb{T}$ be the set of all (finite) plane rooted trees (also called
ordered rooted trees); see e.g., \cite{Drmota2009}. Denote the size (i.e.\ the
number of vertices) of a tree $T$ by $|T|$. The (out)degree of a vertex $v
\in T$, denoted by $d_{T}(v)$, is its number of children in $T$; 
thus leaves have degree $0$ and all other vertices have strictly positive
degree. 
The \emph{degree statistic} of a rooted tree $T$ is the sequence $\mathbf{n}_{T} =
(n_{T}(i))_{i \geq 0}$, where $n_{T}(i) := \#\{v \in T: d_{T}(v) = i\}$ is
the number of vertices of $T$ with $i$ children.
We have
\begin{align} \label{eq1}
|T| = \sum_{i \geq 0} n_{T}(i) = 1 + \sum_{i \geq 0} in_{T}(i).
\end{align}
\noindent A sequence $\mathbf{n} = (n(i))_{i \geq 0}$ of non-negative integers is the degree
statistic of some tree if and only if 
\begin{align} \label{eq2}
\sum_{i \geq 0} n(i) = 1 + \sum_{i \geq 0} in(i),
\end{align}
and we say that $\mathbf{n}$ is a \emph{degree statistic} if \eqref{eq2} holds. In this case, we let $|\mathbf{n}| \coloneqq \sum_{i \geq 0} n(i)$, and we
write $\mathbb{T}_{\mathbf{n}}$ for
the set of plane rooted trees with degree statistic $\mathbf{n}$.
We let $\mathcal{T}_{\mathbf{n}}$ be a uniformly random element of the set
$\mathbb{T}_{\mathbf{n}}$, and we denote this by  
$\mathcal{T}_{\mathbf{n}} \sim {\rm Unif}(\mathbb{T}_{\mathbf{n}})$. For a degree statistic $\mathbf{n}= (n(i))_{i \geq 0}$, denote by $\mathbf{p}(\mathbf{n}) = (p_{i}(\mathbf{n}))_{i \geq 0}$ its empirical degree distribution, i.e., 
\begin{align}\label{pin}
p_{i}(\mathbf{n}) := \frac{n(i)}{|\mathbf{n}|}, \hspace*{4mm} \text{for} \hspace*{2mm} i \geq 0. 
\end{align}

In this paper, we assume the following condition. 
\begin{condition} \label{Condition1}
$\mathbf{n}_{\kappa} = (n_{\kappa}(i))_{i \geq 0}$, $\kk\ge1$ 
are degree
statistics such that 
as $\kappa \rightarrow \infty$:
\begin{enumerate}[label=\upshape(\roman*)]
\item\label{Cond1a} 
$|\mathbf{n}_{\kappa}| \rightarrow \infty$;
\item \label{Cond1b}
for every $i \geq 0$, we have
$p_{i}(\mathbf{n}_{\kappa}) \rightarrow p_{i}$, 
where $\mathbf{p} = (p_{i})_{i \geq 0}$ is a 
probability distribution on $\bbNo$.
\end{enumerate} 
\end{condition}

The degree distribution $\bpnk$ has mean $\sum_{i \geq 0}  ip_i(\bnk) =1-\frac{1}{|\bnk|}<1$. Thus, by Fatou's lemma, if \refCond{Condition1} holds, then $\sum_{i \geq 0} ip_i\le1$. 

\paragraph{The infinite BGW tree.} Let $\mathbf{p} = (p_{i})_{i \geq 0}$ be a probability distribution on $\bbNo := \{0,1,\ldots\}$, with mean $\mu_{\mathbf{p}} \coloneqq \sum_{i \geq 0} i p_{i} \leq 1$.
We define the modified infinite Bienaymé-Galton-Watson (BGW) tree $\mathcal{T}_{\mathbf{p}}^{\infty}$; see \cite{Kesten1986}, \cite{Jonsson2011} or \cite[Section 5]{Svante2012}. In $\mathcal{T}_{\mathbf{p}}^{\infty}$, there are two types of vertices, called normal and special, with the root being special. Normal vertices have offspring (independently) according to the distribution $\mathbf{p}$, while special vertices have offspring (independently) according to a probability distribution $\hat{\mathbf{p}} = (\hat{p}_{i})_{i \geq 0}$ on $\bbNo \cup \{ \infty\}$, where
\begin{align}  \label{ea1}
\hat{p}_{i} \coloneqq 
  \begin{cases}
             ip_{i},  & i =0,1, \dots,\\
             1-\mu_{\mathbf{p}},  & i=\infty.
  \end{cases}
\end{align}
\noindent (If $\mu_{\mathbf{p}} = 1$, then $\hat{\mathbf{p}}$ is simply the size-biased version of $\mathbf{p}$.) All children of a normal vertex are normal. If a special vertex has an infinite number of children they are all normal. Otherwise, all children of a special vertex are normal except for one which is chosen uniformly at random to be special.  

We can now state our main result.  

\begin{theorem} \label{TheoLocalLimit}
Let $(\mathbf{n}_{\kappa})_{\kk\ge1}$ be some degree statistics that satisfy Condition
\ref{Condition1}, and let $\mathcal{T}_{\mathbf{n}_{\kappa}} \sim {\rm Unif}(\mathbb{T}_{\mathbf{n}_{\kappa}})$. Then $\mathcal{T}_{\mathbf{n}_{\kappa}} \dto \mathcal{T}_{\mathbf{p}}^{\infty}$, as $\kk \rightarrow \infty$, in the topology of local convergence.
\end{theorem}

We refer to \cite[Section 6]{Svante2012}, as well as \cite[Section 2]{Delmas2014} and \cite[Section 2]{Delmas2014II}, for several characterisations of the notion of local convergence in the set of trees. The tree $\mathcal{T}_{\mathbf{p}}^{\infty}$ has different characteristics depending on whether $\mu_{\mathbf{p}} = 1$ (the critical case) or $\mu_{\mathbf{p}} < 1$ (the subcritical case). If $\mu_{\mathbf{p}} = 1$, then $\mathcal{T}_{\mathbf{p}}^{\infty}$ is locally finite with an infinite spine, while if $\mu_{\mathbf{p}} < 1$, then $\mathcal{T}_{\mathbf{p}}^{\infty}$ has a finite spine ending with an explosion, that is, a vertex with infinite degree. In particular, when $\mu_{\mathbf{p}} = 0$, $\mathcal{T}_{\mathbf{p}}^{\infty}$ is the non-random infinite star in \cite[Example 5.1]{Svante2012}. The tree $\mathcal{T}_{\mathbf{p}}^{\infty}$ also appears as the local limit of so-called simply generated trees and critical or subcritical BGW trees under various types of conditioning; see \cite{Kesten1986, AldousPit1998, Jonsson2011, Svante2012, Delmas2014, Delmas2014II, AbrahamRo2017, Bouaziz2024}. 

We conclude this introduction by noting the recent work in \cite{Berz2025, Berz2026} on the fringe subtrees of $\mathcal{T}_{\mathbf{n}_{\kappa}}$, which in a sense capture its local structure. Their main results show that, under suitable conditions on the degree statistics $\mathbf{n}_{\kappa}$ (such as Condition~\ref{Condition1}), the asymptotic behaviour of the number of fringe subtrees isomorphic to a given tree mirrors that of BGW trees. This suggests that $\mathcal{T}_{\mathbf{n}_{\kappa}}$ shares a similar local behaviour with BGW trees.

\subsection{Organisation of the paper}

In Sections \ref{SecLoop} and \ref{SecMap}, we apply Theorem \ref{TheoLocalLimit} to study local limits of looptrees of random plane trees with given vertex statistics and random bipartite planar maps with given face degrees. In Section \ref{SecSGT}, we also apply Theorem \ref{TheoLocalLimit} to provide an alternative approach to characterising the local limit for random simply generated trees (or conditioned BGW trees).

The proof of Theorem \ref{TheoLocalLimit} closely follows the robust approach of Janson \cite{Svante2012}. In Section \ref{ForestandDS}, we recall some standard facts on coding finite plane forests by their degree statistics to give exact formulas for the degree distribution of vertices in $\mathcal{T}_{\mathbf{n}}$ (see Lemma \ref{lemma2}). Following the approach of Janson \cite{Svante2012}, we use these formulas to prove Theorem \ref{TheoLocalLimit} in Section \ref{ProofMain}. Informally, it is enough to show the convergence of the degree distribution of vertices in $\mathcal{T}_{\mathbf{n}_{\kk}}$, as $\kk \rightarrow \infty$ (see Lemma \ref{lemma3}).

\subsection{Some notation}\label{SSnot} 
In addition to the notation introduced above, we use the following standard
notation. 

We let $\mathbb{N} \coloneqq \{1, 2, \dots \}$, $\mathbb{N}_{0} \coloneqq \{0, 1, 2, \dots \}$, $\mathbb{Z} \coloneqq \{\dots, -1, 0, 1, \dots\}$. 

For $x \in \mathbb{R}$ and $q \in \mathbb{N}_{0}$, we let $(x)_{q} \coloneqq
x(x-1)\cdots(x-q+1)$ denote the $q$-th falling factorial of $x$. 
(Here $(x)_{0} \coloneqq 1$. 
Note that $(x)_{q} = 0$ whenever $x \in \mathbb{N}_{0}$ and $x-q+1\leq0$.)

We use standard $o$ and $O$ notation, for sequences and
functions of a real variable.

We use $\dto$ for convergence in distribution of a sequence of random variables in some metric space, and $\stackrel{\rm d}{=}$ means equal in distribution.

Unspecified limits are as $\kktoo$.

\section{Application to looptrees} \label{SecLoop} 

Let $\mathbb{T}_{\infty}$ be the set of all (possibly infinite) plane rooted trees; see \cite[Section 6]{Svante2012}. To every rooted plane tree $T \in \mathbb{T}_{\infty}$, we associate a so-called looptree ${\rm Loop}(T)$, which is the graph on the set of vertices of $T$ such that two vertices $u$ and $v$ are joined by an edge in ${\rm Loop}(T)$ if and only if one of the following three conditions is satisfied in $T$: $u$ and $v$ are consecutive siblings of the same parent, or $u$ is the first child (in the lexicographical order) of $v$, or $u$ is the last child of $v$. By convention, a vertex with a unique child gives rise to a cycle of length $2$.

In particular, a vertex $v$ of finite degree $1 \leq d_{T}(v) < \infty$ in $T$ corresponds to a cycle of length $d_{T}(v) + 1$ in ${\rm Loop}(T)$. On the other hand, a vertex of infinite degree corresponds to a bi-infinite path; see \cite[Section 2]{Stef2015}.

\begin{theorem} \label{TheoLocalLimitLoop}
Let $(\mathbf{n}_{\kappa})_{\kk\ge1}$ be degree statistics and $\mathbf{p}$ a probability distribution that satisfy Condition \ref{Condition1}, and let $\mathcal{T}_{\mathbf{n}_{\kappa}} \sim {\rm Unif}(\mathbb{T}_{\mathbf{n}_{\kappa}})$. Then ${\rm Loop}(\mathcal{T}_{\mathbf{n}_{\kappa}}) \dto {\rm Loop}(\mathcal{T}_{\mathbf{p}}^{\infty})$, as $\kk \rightarrow \infty$, in the topology of local convergence.
\end{theorem}

The looptree ${\rm Loop}(\mathcal{T}_{\mathbf{p}}^{\infty})$ was first introduced in \cite[Corollary 2.3]{Stef2015} as the local limit of looptrees associated to simply generated trees. We refer to \cite[Section 2]{Stef2015} for the notion of local convergence in the set of looptrees. 

\begin{proof}[Proof of Theorem \ref{TheoLocalLimitLoop}]
This immediately follows from Theorem \ref{TheoLocalLimit} and \cite[Lemma 2.1]{Stef2015}; the latter shows that the looptree function, from the set of trees to the set of looptrees, is a homeomorphism.
\end{proof}

\section{Application to bipartite planar maps} \label{SecMap}

A \emph{rooted planar map} is a finite, connected multigraph with a distinguished oriented edge (hereafter the root edge) embedded in the two-dimensional sphere and viewed up to orientation-preserving homeomorphisms. A rooted planar map is said to be \emph{pointed} if a vertex is also distinguished. A connected component of the complement of the edges of the graph on the sphere is called a \emph{face}; the \emph{degree} of a face is the number of edges incident to it, counted with multiplicity, i.e.\ an edge incident on both sides to the same face contributes twice to its degree. The rooted planar maps we consider will always be \emph{bipartite}, which means that all faces have even degree. Let $\mathbb{M}$ be the set of finite, bipartite, rooted and pointed planar maps. In this work, we equip $\mathbb{M}$ with the topology of local convergence and let $\mathbb{M}_{\infty}$ be the completion of $\mathbb{M}$ with respect to the topology of local convergence; see \cite{Benjamini2001} or \cite[Section 1.1]{Stefansson2014}. The elements of $\mathbb{M}_{\infty}$ which are not finite are called \emph{infinite} planar maps. 

Let $\mathbf{n} = (n(i))_{i \geq 0}$ be some degree statistic and denote by $\mathbb{M}_{\mathbf{n}} \subset \mathbb{M}$ the (finite) set of bipartite, rooted and pointed planar maps with $n(i)$ faces of degree $2i$ for every $i \geq 1$. It is easy to see that every map in $\mathbb{M}_{\mathbf{n}}$ contains $|\mathbf{n}|-n(0)$ faces and $|\mathbf{n}|-1$ edges so, according to Euler's formula, it has $n(0)+1$ vertices. We let $\mathcal{M}_{\mathbf{n}}$ be a uniformly random element of the set $\mathbb{M}_{\mathbf{n}}$, and we denote this by $\mathcal{M}_{\mathbf{n}} \sim {\rm Unif}(\mathbb{M}_{\mathbf{n}})$.

For a probability distribution $\mathbf{p} = (p_{i})_{i \geq 0}$ on $\bbNo$ with mean $\mu_{\mathbf{p}} = \sum_{i \geq 0} i p_{i} \leq 1$, we let $\mathcal{M}_{\mathbf{p}}^{\infty}$ be the infinite map introduced in \cite[Theorem 1.1]{Stefansson2014} as the local limit of finite, bipartite, rooted and pointed planar maps sampled from a \emph{Boltzmann distribution} (see \cite[Sections 1.1-1.2]{Stefansson2014} for a proper definition), as their number of edges tends to infinity; see also \cite{Chassaing2006, CurienM2013} for the special case of uniform quadrangulations. Note that $\mathbf{p}$ is the probability weight sequence $(\pi_{i})_{i \geq 0}$ in \cite{Stefansson2014}. 

\begin{theorem} \label{TheoLocalLimitMap}
Let $(\mathbf{n}_{\kappa})_{\kk\ge1}$ be degree statistics that satisfy Condition
\ref{Condition1} with $p_{1}< 1$, and let $\mathcal{M}_{\mathbf{n}_{\kappa}} \sim {\rm Unif}(\mathbb{M}_{\mathbf{n}_{\kappa}})$. Then $\mathcal{M}_{\mathbf{n}_{\kappa}} \dto \mathcal{M}_{\mathbf{p}}^{\infty}$, as $\kk \rightarrow \infty$, in the topology of local convergence.
\end{theorem}

The proof of Theorem \ref{TheoLocalLimitMap} follows closely the approach developed in \cite{Stefansson2014}. It relies on two well-known bijections which both preserve degree statistics: one due to Bouttier, Di Francesco, and Guitter \cite{Bouttier2004} between $\mathbb{M}$ and certain labelled two-type trees (also called mobiles), and another one due to Janson and Stef\'ansson \cite{Janson2015} between $\mathbb{T}$ and two-type trees. Following Bj\"ornberg and Stef\'ansson \cite{Stefansson2014}, we will use an extension of these bijections to infinite maps and trees. To avoid repetition, we refer the reader to \cite[Section 2.3 and Section 3.4]{Stefansson2014} for formal definitions. We present only enough detail to show that the argument proceeds as in the proof of \cite[Theorem 1.1]{Stefansson2014} (see \cite[Section 3.2]{Stefansson2014}) by essentially applying Theorem \ref{TheoLocalLimit}.

\begin{proof}[Proof of Theorem \ref{TheoLocalLimitMap}]

A two-type plane tree is a rooted plane tree in which we distinguish vertices at even and odd generations; call the former white and the latter black. We denote by $\mathbb{T}_{\circ, \bullet}$ the set of finite two-type plane trees. Janson and Stef\'ansson \cite{Janson2015} showed that $\mathbb{T}$ and $\mathbb{T}_{\circ, \bullet}$ are in bijection; we shall refer to it as the $\mathbf{JS}$ bijection (i.e., $\mathbf{JS}:\mathbb{T} \rightarrow  \mathbb{T}_{\circ, \bullet}$). Henceforth, we consider only infinite rooted plane trees or infinite two-type plane trees that satisfy one of the following two properties: they are locally finite and they have exactly one infinite self-avoiding path starting at the root called an infinite spine, or they have exactly one vertex of infinite degree and contain no infinite spine (the unique self-avoiding path from the root to the vertex of infinite degree is, in this case, called a finite spine). Let $\bar{\mathbb{T}}_{\infty}$ and $\mathbb{T}_{\circ, \bullet}^{\infty}$ be the sets of such infinite rooted plane trees and infinite two-type plane trees, respectively. We let $\bar{\mathbb{T}}_{\circ, \bullet}^{\infty}$ be the subset of $\mathbb{T}_{\circ, \bullet}^{\infty}$ where only black vertices can have infinite degree. Furthermore, we let $\bar{\mathbb{T}}_{\infty}^{\rm leaf}$ be the subset of $\bar{\mathbb{T}}_{\infty}$ with infinitely many vertices of degree $0$ (i.e., leaves). We equip $\mathbb{T} \cup \bar{\mathbb{T}}_{\infty}^{\rm leaf}$ and $\mathbb{T}_{\circ, \bullet} \cup \bar{\mathbb{T}}_{\circ, \bullet}^{\infty}$ with the topology of local convergence; see \cite[Section 2.1]{Stefansson2014}. In \cite[Section 3.4]{Stefansson2014}, it has been shown that the Janson and Stef\'ansson bijection extends to a function, that we denote again by $\mathbf{JS}$, from $\mathbb{T} \cup \bar{\mathbb{T}}_{\infty}^{\rm leaf}$ to $\mathbb{T}_{\circ, \bullet} \cup \bar{\mathbb{T}}_{\circ, \bullet}^{\infty}$. Moreover, \cite[Proposition 3.4]{Stefansson2014} implies that the function $\mathbf{JS}$ is continuous.

For a two-type tree $T \in \mathbb{T}_{\circ, \bullet} \cup \bar{\mathbb{T}}_{\circ, \bullet}^{\infty}$, we denote by $V_{\circ}(T)$ and $V_{\bullet}(T)$ the sets of its white and black vertices, respectively. A labelling $\lambda$ of a two-type tree $T \in \mathbb{T}_{\circ, \bullet} \cup \bar{\mathbb{T}}_{\circ, \bullet}^{\infty}$ is a function defined from $V_{\circ}(T)$ to $\mathbb{Z}$ such that the root of $T$ is labelled $0$ and, for every black vertex, the increments of the labels of its white neighbours in clockwise order are greater than or equal to $-1$. If $T$ has an infinite spine, then $\inf_{v \in S^{\circ}(T)} \lambda(v) = -\infty$, where $S^{\circ}(T)$ is the set of white vertices on the spine of $T$. If $T$ has a vertex $v$ of infinite degree, then $\inf_{i \geq 0} \lambda(v_{i}) = \inf_{i < 0} \lambda(v_{i}) = -\infty$, where $(v_{i})_{i \in \mathbb{Z}}$ are the children of $v$ ordered from left to right (the latter understood in the sense of the definition given in \cite[Section 2.1]{Stefansson2014}). 
The labelled two-type tree  $(T, \lambda)$ is called a mobile. Let $\mathbb{LT}_{\circ, \bullet}$ be the set of finite labelled two-type trees obtained by labelling trees in $\mathbb{T}_{\circ, \bullet}$ and let $\mathbb{LT}_{\circ, \bullet}^{\infty}$ be the set of infinite labelled two-type trees obtained by labelling trees in $\bar{\mathbb{T}}_{\circ, \bullet}^{\infty}$. We refer to \cite[Section 2.2]{Stefansson2014} for further details. We equip $\mathbb{LT}_{\circ, \bullet} \cup \mathbb{LT}_{\circ, \bullet}^{\infty}$ with the topology of \cite[(2.5)]{Stefansson2014} and refer to it as the topology of local convergence. Bouttier, Di Francesco, and Guitter \cite{Bouttier2004} show that $\mathbb{M}$ and $\{-1,1\}\times\mathbb{LT}_{\circ, \bullet}$ are in bijection. We denote this bijection by $\mathbf{BDG}$ (i.e., $\mathbf{BDG}:\{-1,1\}\times\mathbb{LT}_{\circ, \bullet} \rightarrow \mathbb{M}$). \cite[Proposition 2.1]{Stefansson2014} shows that the Bouttier, Di Francesco, and Guitter bijection extends to a function, that we denote again by $\mathbf{BDG}$, from $\{-1,1\}\times (\mathbb{LT}_{\circ, \bullet} \cup \mathbb{LT}_{\circ, \bullet}^{\infty})$ to $\mathbb{M}_{\infty}$. We give $\{-1,1\}$ the discrete topology and $\{-1,1\}\times (\mathbb{LT}_{\circ, \bullet} \cup \mathbb{LT}_{\circ, \bullet}^{\infty})$ the product topology. Then, \cite[Proposition 2.1]{Stefansson2014} also shows that $\mathbf{BDG}$ is continuous.

Let $\mathbf{n} = (n(i))_{i \geq 0}$ be some degree statistic and denote by $\mathbb{T}_{\circ, \bullet}(\mathbf{n})$ the set of two-type trees with $n(i)$ black vertices with degree $i$ (equivalently $i-1$ children), for every $i \geq 1$.
Every two-type tree in $\mathbb{T}_{\circ, \bullet}(\mathbf{n})$ has $n(0)$ white vertices and $|\mathbf{n}|-1$ edges. We let $\mathcal{T}_{\mathbf{n}}^{\circ, \bullet}$ be a uniformly random element of the set $\mathbb{T}_{\circ, \bullet}(\mathbf{n})$, and we denote this by $\mathcal{T}_{\mathbf{n}}^{\circ, \bullet} \sim {\rm Unif}(\mathbb{T}_{\circ, \bullet}(\mathbf{n}))$. Let further $\mathbb{LT}_{\circ, \bullet}(\mathbf{n})$ be the set of labelled two-type trees obtained by labelling trees in $\mathbb{T}_{\circ, \bullet}(\mathbf{n})$. We let $\mu_{\mathbf{n}}^{\circ, \bullet}$ be the probability measure on $\{-1,1\} \times \mathbb{LT}_{\circ, \bullet}(\mathbf{n})$ given by 
\begin{align}
\mu_{\mathbf{n}}^{\circ, \bullet}((\epsilon, (T,\lambda))) = \frac{1}{2 |\mathbb{T}_{\circ, \bullet}(\mathbf{n})|} \prod_{v \in V_{\bullet}(T)} \binom{2d_{T}(v)+1}{d_{T}(v)}^{-1},
\end{align}
\noindent for $(\epsilon, (T,\lambda)) \in \{-1,1\} \times \mathbb{LT}_{\circ, \bullet}(\mathbf{n})$ (compare with \cite[(2.9)]{Stefansson2014}). Here, the term $\prod_{v \in V_{\bullet}(T)} \binom{2d_{T}(v)+1}{d_{T}(v)}$ is the number of ways one can assign labels to the white vertices of a finite tree $T \in \mathbb{T}_{\circ, \bullet}(\mathbf{n})$ (recall that a black vertex $v$ has $d_{T}(v)$ children and thus $d_{T}(v)+1$ white neighbours). Janson and Stef\'ansson \cite{Janson2015} show that $\mathbb{T}_{\mathbf{n}}$ and $\mathbb{T}_{\circ, \bullet}(\mathbf{n})$ are in bijection. In particular, we have that $|\mathbb{T}_{\circ, \bullet}(\mathbf{n})| = |\mathbb{T}_{\mathbf{n}}|$. Moreover, a random element $(\epsilon_{\mathbf{n}}, (\mathcal{T}_{\mathbf{n}}^{\circ, \bullet},\lambda_{\mathbf{n}}))$ in $\{-1,1\} \times \mathbb{LT}_{\circ, \bullet}(\mathbf{n})$ distributed by the measure $\mu_{\mathbf{n}}^{\circ, \bullet}$ can be constructed as follows:
\begin{enumerate}[label=\upshape(\alph*)]
\item \label{(a)} Consider $\mathcal{T}_{\mathbf{n}} \sim {\rm Unif}(\mathbb{T}_{\mathbf{n}})$ and define $\mathcal{T}_{\mathbf{n}}^{\circ, \bullet} := \mathbf{JS}(\mathcal{T}_{\mathbf{n}})$. In particular, $\mathcal{T}_{\mathbf{n}}^{\circ, \bullet} \sim {\rm Unif}(\mathbb{T}_{\circ, \bullet}(\mathbf{n}))$.
\item \label{(b)}  Given $\mathcal{T}_{\mathbf{n}}^{\circ, \bullet}$, give its root the label $0$ and equip each black vertex with degree $r \in \mathbb{N}$ with an independent random vector with law $(\xi_{1}, \dots, \xi_{r})$ conditioned on $\xi_{1}+ \dots+ \xi_{r} = 0$, where $(\xi_{i})_{i \geq 1}$ are i.i.d.\ copies of a random variable $\xi$ such that $\mathbb{P}(\xi = k) = 2^{-k-2}$, for $k=-1,0,1, 2, \dots$. These random vectors provide the increments of the labels of the white vertices clockwise around each black vertex. This provides a labelling $\lambda_{\mathbf{n}}$.
\item \label{(c)}  Let $\epsilon_{\mathbf{n}}$ be uniformly distributed on $\{-1,1\}$ and independent of $(\mathcal{T}_{\mathbf{n}}^{\circ, \bullet},\lambda_{\mathbf{n}})$. 
\end{enumerate}
\noindent On the other hand, Bouttier, Di Francesco, and Guitter \cite{Bouttier2004} show that $\mathbb{M}_{\mathbf{n}}$ and $\{-1,1\} \times \mathbb{LT}_{\circ, \bullet}(\mathbf{n})$ are in bijection. Therefore, from the above construction, we have that:
\begin{align}
\mathbf{BDG}(\epsilon_{\mathbf{n}}, (\mathcal{T}_{\mathbf{n}}^{\circ, \bullet},\lambda_{\mathbf{n}})) = \mathbf{BDG}(\epsilon_{\mathbf{n}}, (\mathbf{JS}(\mathcal{T}_{\mathbf{n}}),\lambda_{\mathbf{n}})) \sim {\rm Unif}(\mathbb{M}_{\mathbf{n}}).
\end{align}

\noindent Hence Theorem \ref{TheoLocalLimitMap} follows from the continuity of $\mathbf{BDG}$ provided that $(\epsilon_{\mathbf{n}_{\kk}}, (\mathcal{T}_{\mathbf{n}_{\kk}}^{\circ, \bullet},\lambda_{\mathbf{n}_{\kk}}))$ converges to the infinite labelled two-type tree defined in \cite[Section 3.2]{Stefansson2014} and denoted by $\vartheta$ there, in the topology of local convergence. To see this, we argue as in \cite[Proof of Lemma 3.2]{Stefansson2014}. Note that the continuity of $\mathbf{JS}$ and Theorem \ref{TheoLocalLimit} imply that $\mathbf{JS}(\mathcal{T}_{\mathbf{n}_{\kk}}) \dto \mathbf{JS}(\mathcal{T}_{\mathbf{p}}^{\infty})$, as $\kk \rightarrow \infty$, in the topology of local convergence (provided that $\mathcal{T}_{\mathbf{p}}^{\infty} \in \bar{\mathbb{T}}_{\infty}^{\rm leaf}$ a.s., which is true as soon as $p_{1} < 1$). Then, it suffices to check the convergence of the labelling. Recall that the label increments around different black vertices are independent and moreover, the increments around a black vertex of finite degree in $\mathbf{JS}(\mathcal{T}_{\mathbf{n}_{\kk}})$ and $\mathbf{JS}(\mathcal{T}_{\mathbf{p}}^{\infty})$ are distributed as in \ref{(b)} above. Thus we are done if the increments around a black vertex of degree that tends to infinity converge. This follows from \cite[Theorem 11.7]{Svante2012}, that is, for each integer $R \geq 1$ and all $k_{1}, \dots, k_{R} \in \{-1, 0, 1, \dots \}$, we have that:
\begin{align}
\lim_{m \rightarrow \infty} \mathbb{P}(\xi_{1} = k_{1}, \dots, \xi_{R}=k_{R}| \xi_{1}+\dots+\xi_{m}=0) = \mathbb{P}(\xi_{1} = k_{1}, \dots, \xi_{R}=k_{R}). 
\end{align}

This ends the proof.
\end{proof}

\section{Application to simply generated trees}  \label{SecSGT}

Let $\mathbb{T}_{n}$ denote the (finite) subset of all plane rooted trees of size $n \in \mathbb{N}$. Let $\mathbf{w} = (w_{i})_{i \geq 0}$ be a sequence of non-negative real weights with $w_{0}>0$ and $w_{i} >0$ for at least one $i \geq 2$. For a finite rooted plane tree $T \in \mathbb{T}$, we define the weight of $T$ to be
\begin{align}\label{fi1}
w(T) \coloneqq \prod_{v \in T} w_{d_{T}(v)}
=\prod_{i\ge0}w_i^{n_T(i)}. 
\end{align}
\noindent For $n \in \mathbb{N}$, let $Z_{n}(\mathbf{w}) = \sum_{T \in \mathbb{T}_{n}}w(T)$. If $Z_{n}(\mathbf{w}) >0$, then we define the random tree $\mathcal{T}_{\mathbf{w},n}$ by picking an element of $\mathbb{T}_{n}$ at random with probability proportional to its weight, i.e., 
\begin{align} \label{eq33}
\mathbb{P}(\mathcal{T}_{\mathbf{w},n} = T) = \frac{w(T)}{Z_{n}(\mathbf{w})}, \hspace*{4mm} \text{for} \hspace*{2mm} T \in \mathbb{T}_{n}. 
\end{align}
\noindent The random tree $\mathcal{T}_{\mathbf{w},n}$ is called a simply
generated tree of size $n$ and weight sequence $\mathbf{w}$; see
e.g.\ \cite{Drmota2009} and  \cite{Svante2012}. 
If $\mathbf{w}$ is a probability distribution (i.e., $\sum_{i \geq 0} w_{i} = 1$), then $\mathcal{T}_{\mathbf{w},n}$ is a BGW tree with offspring distribution $\mathbf{w}$ conditioned to have $n$ vertices. 

Let $\Phi_{\mathbf{w}}(z) = \sum_{i \geq 0} w_{i} z^{i}$ be the generating
  function of the weight sequence $\mathbf{w}$, and let $\rho_{\mathbf{w}}
  \in [0, \infty]$ be its radius of convergence. 
For $0 \leq s < \rho_{\mathbf{w}}$, we let
\begin{align}\label{fi2}
\Psi_{\mathbf{w}}(s) := \frac{s \Phi_{\mathbf{w}}^{\prime}(s) }{\Phi_{\mathbf{w}}(s) } = \frac{\sum_{i \geq 0} i w_{i}s^{i}}{\sum_{i \geq 0} w_{i}s^{i}}. 
\end{align}
Furthermore, if $\Phi_{\mathbf{w}}(\rho_{\mathbf{w}}) < \infty$, 
we also define $\Psi_{\mathbf{w}}(\rho_{\mathbf{w}})$ by \eqref{fi2};
if
  $\Phi_{\mathbf{w}}(\rho_{\mathbf{w}}) = \infty$ then we define
$\Psi_{\mathbf{w}}(\rho_{\mathbf{w}}) 
:= \lim_{s \uparrow \rho_{\mathbf{w}}} \Psi_{\mathbf{w}}(s)$; the limit
exists in $[0,\infty]$ by \cite[Lemma  3.1 (i)]{Svante2012}. 
Let $\nu_{\mathbf{w}} :=
  \Psi_{\mathbf{w}}(\rho_{\mathbf{w}}) \in [0, \infty]$, and define 
\begin{align}\label{fi3} 
\tau_{\mathbf{w}} = \begin{cases}
              \rho_{\mathbf{w}} & \text{if }  \nu_{\mathbf{w}} < 1,\\
             \Psi^{-1}_{\mathbf{w}}(1)  & \text{if }  \nu_{\mathbf{w}}\ge1. \\
              \end{cases}
\end{align}
(When $\rho_\mathbf{w}=0$, this means that $\nu_{\mathbf{w}}=\Psi_{\mathbf{w}}(0)=0$ and thus $\tau_\mathbf{w}=0$.) It follows from \cite[Lemma 3.1]{Svante2012} that
\begin{align}\label{sf0}
\rho_\bw>0\iff\nu_\bw>0\iff \tau_\bw>0.  
\end{align}

Define 
\begin{align}\label{sf1}
\theta_{i}(\mathbf{w}) = \frac{w_{i} \tau_{\mathbf{w}}^{i}}{\Phi_{\mathbf{w}}(\tau_{\mathbf{w}})}, \hspace*{4mm} \text{for} \hspace*{2mm} i \geq 0.
\end{align}
\noindent Then, by \cite[Theorem 7.1]{Svante2012}, $\theta(\mathbf{w}) = (\theta_{i}(\mathbf{w}))_{i \geq 0}$  is
a probability distribution with expectation $\mu_{\mathbf{w}} = \min(1,
\nu_{\mathbf{w}})$ and variance $\sigma^{2}_{\mathbf{w}} = \tau_{\mathbf{w}}
\Psi_{\mathbf{w}}^{\prime}(\tau_{\mathbf{w}}) \in [0, \infty]$.

\begin{theorem} \label{TheoLocalLimitSGT}
Let $\mathbf{w}$ be a sequence of non-negative real weights with $w_{0}>0$ and $w_{i} >0$ for at least one $i \geq 2$. For $n \in \mathbb{N}$ with $Z_{n}(\mathbf{w}) >0$, let $\mathcal{T}_{\mathbf{w},n}$ be a simply generated tree of size $n$ and
weight sequence $\mathbf{w}$. Then $\mathcal{T}_{\mathbf{w},n} \dto \mathcal{T}_{\theta(\mathbf{w})}^{\infty}$, as $n \rightarrow \infty$ (along integers $n$ such that $Z_{n}(\mathbf{w}) >0$), in the topology of local convergence.
\end{theorem}

Theorem \ref{TheoLocalLimitSGT} was proved in \cite[Theorem 7.1]{Svante2012} by a direct characterisation of the distribution of the limit tree. However, as illustrated in \cite{Berz2025, Berz2026} regarding the study of fringe trees, results for random trees with given vertex degrees can be used to obtain corresponding results for simply generated trees (or conditioned BGW trees) by conditioning on the tree's degree statistic. This section aims to demonstrate this conditioning method.

\begin{proof}[Proof of Theorem \ref{TheoLocalLimitSGT}]
Let $\mathbf{n}_{\mathcal{T}_{\mathbf{w},n}} = (n_{\mathcal{T}_{\mathbf{w},n}}(i))_{i \geq 0}$ be the (random) degree statistic of $\mathcal{T}_{\mathbf{w},n}$ and $\mathbf{p}(\mathbf{n}_{\mathcal{T}_{\mathbf{w},n}})$ be its (empirical) degree distribution. Let $\mathcal{P}(\mathbb{N}_{0})$ be the set of probability measures on $\mathbb{N}_{0}$ equipped with the weak topology. By \cite[Theorem 7.11]{Svante2012}, we have that, as $n \rightarrow \infty$,
\begin{align} \label{eq31}
\mathbf{p}(\mathbf{n}_{\mathcal{T}_{\mathbf{w},n}}) \dto \theta(\mathbf{w}), 
\end{align}
\noindent (along integers $n$ such that $Z_{n}(\mathbf{w}) >0$) in $\mathcal{P}(\mathbb{N}_{0})$. By the Skorohod coupling theorem \cite[Theorem 4.30]{Kallenberg2002}, we can and will assume that the convergence in \eqref{eq31} holds a.s.; in other words, Condition \ref{Condition1} holds a.s.\ for the degree statistics $\mathbf{n}_{\mathcal{T}_{\mathbf{w},n}}$. Moreover, e.g.\ by resampling $\mathcal{T}_{\mathbf{w},n}$ conditioned on 
$\mathbf{n}_{\mathcal{T}_{\mathbf{w},n}}$, we may assume that 
conditioned on the sequence of degree statistics
$(\mathbf{n}_{\mathcal{T}_{\mathbf{w},n}})_{n=1}^\infty$,
the random trees $\mathcal{T}_{\mathbf{w},n}$, $n\ge1$,  are independent. 

As noted in \cite{Berz2025, Berz2026}, for any fixed degree statistic $\mathbf{n}=(n(i))_{i \geq 0}$ with $\mathbb{P}(\mathbf{n}_{\mathcal{T}_{\mathbf{w},n}} = \mathbf{n}) >0$, it follows from \eqref{eq33}, see e.g.\ \cite[Proposition 8]{Addario2024}, that 
conditionally given 
$\mathbf{n}_{\mathcal{T}_{\mathbf{w},n}} = \mathbf{n}$, 
we have $\mathcal{T}_{\mathbf{w},n} \sim {\rm Unif}(\mathbb{T}_{\mathbf{n}})$. Then, we may apply Theorem \ref{TheoLocalLimit}
conditioned on the sequence of degree statistics
$(\mathbf{n}_{\mathcal{T}_{\mathbf{w},n}})_{n=1}^\infty$; 
this shows that $\mathcal{T}_{\mathbf{w},n} \dto \mathcal{T}_{\theta(\mathbf{w})}^{\infty}$ holds conditioned on
$(\mathbf{n}_{\mathcal{T}_{\mathbf{w},n}})_{n=1}^\infty$. Therefore, $\mathcal{T}_{\mathbf{w},n} \dto \mathcal{T}_{\theta(\mathbf{w})}^{\infty}$
also holds unconditionally by the dominated convergence theorem. 
\end{proof}

\begin{remark}\label{RGWequiv}
Recall that for any weight sequence $\mathbf{w}$ and any constants $a,b >0$,
the weight sequence $\hbw = (\hw_{i})_{i \geq 0}$ with $\hw_{i} := ab^{i}w_{i}$ is
equivalent to $\mathbf{w}$, i.e., it satisfies
$\mathcal{T}_{\mathbf{w},n} \stackrel{\rm d}{=} \mathcal{T}_{\hbw,n}$
for all $n$ for which either (and thus both) of the random trees is defined;
this is a consequence of (\ref{eq33}). In the setting of
Theorem \ref{TheoLocalLimitSGT},
if $\rho_{\mathbf{w}} > 0$, then the weight sequence $\mathbf{w}$ is
equivalent to the weight sequence
$\theta(\mathbf{w}) = (\theta_{i}(\mathbf{w}))_{i \geq 0}$, which is a
probability distribution with mean $\mu_{\mathbf{w}}=\min(1,\nu_{\bw})$;
see further \cite[Section 7]{Svante2012}. Thus, if $\rho_{\mathbf{w}} > 0$, we can
regard $\mathcal{T}_{\mathbf{w},n}$ as a BGW tree
$\mathcal{T}_{\theta(\mathbf{w}),n}$ with offspring distribution
$\theta(\mathbf{w})$ conditioned to have $n$ vertices.
This explains the appearance of $\theta(\bw)$ in \refT{TheoLocalLimitSGT},
and it shows that there is no real loss of generality in considering (as is
often done) only the case $\tau_\bw=1$, where $\gth(\bw)=\bw$.
Note that the
conditioned BGW tree $\mathcal{T}_{\theta(\mathbf{w}),n}$
is critical if $\nu_{\mathbf{w}} \geq 1$,
and subcritical if $0 < \nu_{\mathbf{w}} < 1$.
\end{remark}

\begin{remark}
Theorem \ref{TheoLocalLimit} can also be used to extend Theorem \ref{TheoLocalLimitSGT} to BGW trees conditioned on the number of vertices with out-degrees in a specified set $\mathcal{A} \subseteq \mathbb{N}_{0}$. Several properties of such conditioned BGW trees have been investigated in the literature (see, e.g., \cite{Igor2012, Pitman2015, Rizzolo2015, Paul2020}), including their local limits \cite{Delmas2014, Delmas2014II}. The conditioning method employed in the proof of Theorem \ref{TheoLocalLimitSGT} applies to these more general settings, provided that the tree's degree statistics satisfy an analogue of \eqref{eq31} as the number of vertices with out-degrees in $\mathcal{A}$ grows. This condition has been established, for instance, in \cite{Paul2020} in the case where the associated offspring distribution is critical and either has finite variance or belongs to the domain of attraction of a stable law with index $\alpha \in (1,2]$. We leave the details to the interested reader. 
\end{remark}

\section{Forests and degree statistics} \label{ForestandDS}

In this section, we provide exact formulas for the degree distribution of the first vertices in trees with given degree statistics, using results on random forests.

A finite plane forest with $r \in \mathbb{N}$ rooted trees $F = (T_{1}, \dots, T_{r})$ is a finite sequence of $r$ finite rooted plane trees. Let $\mathbb{F}_{r}$ be the set of all finite plane forests with $r$ rooted trees. Denote the size, i.e.\ the number of vertices, of a forest $F$ by $|F|$. The degree of a vertex $v
\in F$, denoted $d_{F}(v)$, is its number of children in $F$. The degree statistic of a forest $F$ is the sequence $\mathbf{n}_{F} = (n_{F}(i))_{i \geq 0}$, where $n_{F}(i) := \#\{v \in F: d_{F}(v) = i\}$ is the number of vertices of $F$ with $i$ children. We have
\begin{align} \label{eq4}
|F| = \sum_{i \geq 0} n_{F}(i) = r + \sum_{i \geq 0} in_{F}(i).
\end{align}
\noindent A sequence $\mathbf{n} = (n(i))_{i \geq 0}$ is the degree
statistic of some forest with $r$ rooted trees if and only if 
\begin{align} \label{eq5}
\sum_{i \geq 0} n(i) = r + \sum_{i \geq 0} in(i).
\end{align}
\noindent We let $|\mathbf{n}| \coloneqq \sum_{i \geq 0} n(i)$, and we write $\mathbb{F}_{\mathbf{n},r}$ for
the set of forests with $r$ rooted trees with degree statistic $\mathbf{n}$. It is known (see, e.g., \cite[Exercise 6.2.1]{Pitman2006}) that
\begin{align}\label{eq6}
|\mathbb{F}_{\mathbf{n}, r}| = 
\frac{r}{|\mathbf{n}|} \frac{|\mathbf{n}|!}{\prod_{i \geq 0} n(i)!}. 
\end{align}
In particular, if $\mathbf{n}$ is a \emph{degree statistic} that satisfies \eqref{eq2}, then by definition $\mathbb{T}_{\mathbf{n}} = \mathbb{F}_{\mathbf{n}, 1}$.

We recall some well-known facts about representations of rooted plane forests by degree statistics; see \cite[Section 6.1-6.2]{Pitman2006} and \cite[Section 15]{Svante2012}. Let $\mathbb{F}_{n,r} \coloneqq \{ F \in \mathbb{F}_{r}: |F| = n\}$, for $n \in \mathbb{N}$. Fix $F\in \mathbb{F}_{n,r}$ and let $v_{1}, \dots, v_{n}$ be its vertices, listed in depth-first order (that is, lexicographical order). We define the (depth-first) degree sequence of $F$ as $\mathbf{d}_{F} = (d_{F}(v_{1}), \dots, d_{F}(v_{n}))$. The map $F \mapsto \mathbf{d}_{F}$ is a bijection between $\mathbb{F}_{n,r}$ and $\mathbb{D}_{n,r}$, where
\begin{align} \label{eq7}
\mathbb{D}_{n,r} \coloneqq \left \{ (d_{1}, \dots, d_{n}) \in \mathbb{N}_{0}^{n}: \sum_{i=1}^{k} d_{i} \geq k+1-r, \, \, \text{for} \, \, 1 \leq k < n, \, \, \text{and} \, \, \sum_{i=1}^{n} d_{i} = n-r \right \}. 
\end{align}
\noindent We let 
\begin{align} \label{eq8}
\mathbb{B}_{n,r} \coloneqq \left \{ (d_{1}, \dots, d_{n}) \in \mathbb{N}_{0}^{n}: \sum_{i=1}^{n} d_{i} = n-r \right \}. 
\end{align}
\noindent Then $\mathbb{D}_{n,r} \subseteq \mathbb{B}_{n,r}$, and given $\mathbf{d} = (d_{1}, \dots, d_{n}) \in  \mathbb{B}_{n,r}$, exactly $r$ of the cyclic shifts of $\mathbf{d}$ belong to $\mathbb{D}_{n,r}$. This defines an $n$-to-$r$ map between $\mathbb{B}_{n,r}$ and $\mathbb{D}_{n,r}$, and thus an $n$-to-$r$ map between $\mathbb{B}_{n,r}$ and $\mathbb{F}_{n,r}$. For $r=1$, $\mathbb{F}_{1} = \mathbb{T}$. In particular, recalling that $\mathbb{T}_{n}$ denotes the set of plane rooted trees of size $n$ (see Section \ref{SecSGT}), we have $\mathbb{T}_{n} = \{ T \in \mathbb{T}: |T| = n\} = \mathbb{F}_{n,1}$. We denote the (depth-first) degree sequence of $T \in \mathbb{T}_{n}$ as $\mathbf{d}_{T} = (d_{T}(v_{1}), \dots, d_{T}(v_{n}))$, and let $\mathbb{D}_{n} \coloneqq \mathbb{D}_{n,1}$, $\mathbb{B}_{n} \coloneqq  \mathbb{B}_{n,1}$.

We define, for a given degree statistic $\mathbf{n} = (n(i))_{i \geq 0}$ satisfying \eqref{eq5}, 
\begin{align} \label{eq9}
\mathbb{B}_{\mathbf{n},r} \coloneqq \left \{ (d_{1}, \dots, d_{|\mathbf{n}|}) \in \mathbb{N}_{0}^{|\mathbf{n}|}: \# \{ 1 \leq j \leq |\mathbf{n}|: d_{j} = i\} = n(i),  \, \, \text{for every} \, \, i \geq 0 \right \}. 
\end{align}
\noindent Note that $\mathbb{B}_{\mathbf{n},r} \subseteq \mathbb{B}_{|\mathbf{n}|,r}$. We also define $\mathbb{D}_{\mathbf{n},r} \coloneqq \mathbb{B}_{\mathbf{n},r} \cap \mathbb{D}_{|\mathbf{n}|,r}$. For $r=1$, we let $\mathbb{B}_{\mathbf{n}} \coloneqq \mathbb{B}_{\mathbf{n},1}$ and $\mathbb{D}_{\mathbf{n}} \coloneqq \mathbb{D}_{\mathbf{n},1}$.  

The next result is the analogue of \cite[Lemma 15.9]{Svante2012} in our setting. It provides
exact formulas of the degree distribution of vertices in $\mathcal{T}_{\mathbf{n}}$. 

\begin{lemma} \label{lemma2}
Let $\mathbf{n}$ be a degree statistic that satisfies \eqref{eq2} and let $\mathcal{T}_{\mathbf{n}} \sim {\rm Unif}(\mathbb{T}_{\mathbf{n}})$. Let $T \in \mathbb{T}$ have size $\ell \coloneqq |T|$, and let $v_{1}, \dots, v_{\ell}$ be its vertices in depth-first order. Suppose that $r_{1}, \dots, r_{\ell} \in \mathbb{N}_{0}$ such that $r_{i} \geq d_{T}(v_{i})$, for all $i =1, \dots, \ell$. Define $a(i) \coloneqq \# \{1 \leq j \leq \ell: r_{j} = i \}$, for $i \in \mathbb{N}_{0}$. If $|\mathbf{n}| > \ell$, then
\begin{align} \label{eq15}
\mathbb{P}(d_{\mathcal{T}_{\mathbf{n}}}(v_{1})=r_{1}, \dots, d_{\mathcal{T}_{\mathbf{n}}}(v_{\ell})=r_{\ell}) = \left(\sum_{i=1}^{\ell} r_{i} + 1 -\ell  \right)\frac{|\mathbf{n}|}{|\mathbf{n}| -\ell} \frac{\prod_{i \geq 0}(n(i))_{a(i)}}{(|\mathbf{n}|)_{\ell}}.
\end{align}
\end{lemma}

\begin{proof}
If $n(i) < a(i)$ for some $i \geq 0$, then both sides of \eqref{eq15} are $0$. Assume therefore that $n(i) \geq a(i)$ for all $i \geq 0$. Let $r \coloneqq r_{1}+ \dots +r_{\ell}$. Since $\sum_{i=1}^{\ell} d_{T}(v_{i}) = |T|-1 = \ell-1$ and $r_{i} \geq d_{T}(v_{i})$ for all $i =1, \dots, \ell$, we have $r+1-\ell \geq 0$. If $r+1-\ell = 0$, then $r_{i} = d_{T}(v_{i})$ for all $i =1, \dots, \ell$, so any $T^{\prime} \in \mathbb{T}_{\mathbf{n}}$ with $d_{T^{\prime}}(v_{1}) = r_{1}, \dots, d_{T^{\prime}}(v_{\ell}) = r_{\ell}$ contains $T$ and every vertex of $T$ has the same children in $T^{\prime}$ as in $T$; hence $T^{\prime} = T$ and $|\mathbf{n}| = \ell$, which contradicts $|\mathbf{n}| > \ell$. Thus, in this case, both sides of \eqref{eq15} are $0$, and we may assume that $r+1-\ell \geq 1$.

For $T^{\prime} \in \mathbb{T}_{\mathbf{n}}$ such that $d_{T^{\prime}}(v_{i}) \geq d_{T}(v_{i})$, for $i =1, \dots, \ell$, we have that $T \subset T^{\prime}$ (i.e., $T^{\prime}$ contains $T$ as a subtree). Let $T^{\prime} \in \mathbb{T}_{\mathbf{n}}$ such that $T \subset T^{\prime}$. For such trees $T^{\prime}$, we order its vertices as follows. First, we consider the vertices of $T$ in depth-first order (i.e., $v_{1}, \dots, v_{\ell}$), and then the remaining vertices of $T^{\prime}$ in depth-first order; let $\mathbf{b}_{T^{\prime}} \coloneqq (d_{T^{\prime}}(v_{1}), \dots, d_{T^{\prime}}(v_{\ell}), \dots)$ be the degree sequence of $T^{\prime}$ in the above order. Let 
\begin{align} \label{eq16}
\mathbb{A}_{\mathbf{n}, \ell} \coloneqq \{T^{\prime} \in \mathbb{T}_{\mathbf{n}}: d_{T^{\prime}}(v_{1}) = r_{1}, \dots, d_{T^{\prime}}(v_{\ell}) = r_{\ell} \}.
\end{align}
\noindent In particular, if $T^{\prime} \in \mathbb{A}_{\mathbf{n}, \ell}$, then  $T \subset T^{\prime}$, and moreover, $\mathbf{b}_{T^{\prime}} \in \mathbb{D}_{\mathbf{n}}$. Conversely, every sequence $(d_{1}, \dots, d_{|\mathbf{n}|}) \in \mathbb{D}_{\mathbf{n}}$ such that $d_{1}=r_{1}, \dots, d_{\ell} =r_{\ell}$ is the degree sequence of a unique tree in $\mathbb{A}_{\mathbf{n}, \ell}$. 

Recall that  $r = r_{1}+ \dots +r_{\ell}$ and note that $\sum_{i \geq 0} a(i) = \ell$. Define $\tilde{\mathbf{n}} = (\tilde{n}(i))_{i \geq 0}$ by letting $\tilde{n}(i) = n(i)$, for $i \neq r_{1}, \dots, r_{\ell}$, and  $\tilde{n}(i) = n(i)-a(i)$ otherwise. In particular, \eqref{eq2} implies that
\begin{align}  \label{eq17}
\sum_{i \geq 0} \tilde{n}(i) = \sum_{i \geq 0} n(i) -\ell = \sum_{i \geq 0} i n(i) +1-\ell= \sum_{i \geq 0} i \tilde{n}(i) + r + 1 - \ell,
\end{align}
\noindent that is, $\tilde{\mathbf{n}}$ satisfies \eqref{eq5}. Thus, it is the degree statistic of a forest in $\mathbb{F}_{\tilde{\mathbf{n}}, r+1-\ell}$. Note also that $|\tilde{\mathbf{n}}| = |\mathbf{n}| -\ell$. 

Consider $(d_{1}, \dots, d_{|\mathbf{n}|}) \in \mathbb{B}_{\mathbf{n}}$. If $d_{1}=r_{1}, \dots, d_{\ell} =r_{\ell}$, then $(d_{\ell +1}, \dots, d_{|\mathbf{n}|}) \in \mathbb{B}_{\tilde{\mathbf{n}}, r+1-\ell}$. Furthermore, $(d_{\ell+1}, \dots, d_{|\mathbf{n}|})$ is obtained by dropping the first $\ell$ terms from the degree sequence of a tree in $\mathbb{A}_{\mathbf{n}, \ell}$  if and only if $(d_{\ell+1}, \dots, d_{|\mathbf{n}|}) \in \mathbb{D}_{\tilde{\mathbf{n}}, r+1-\ell}$. On the other hand, recall that for any $(d_{\ell +1}, \dots, d_{|\mathbf{n}|}) \in \mathbb{B}_{\tilde{\mathbf{n}}, r+1-\ell}$, exactly $r+1-\ell$ of the $|\mathbf{n}| -\ell$ cyclic shifts of $(d_{\ell +1}, \dots, d_{|\mathbf{n}|})$ belong to $\mathbb{D}_{\tilde{\mathbf{n}}, r+1-\ell}$ (i.e., yield a degree sequence of a tree in $\mathbb{A}_{\mathbf{n}, \ell}$). Then, by considering all trees $\mathbb{A}_{\mathbf{n}, \ell}$ and the $|\mathbf{n}| -\ell$ cyclic shifts of $(d_{\ell +1}, \dots, d_{|\mathbf{n}|})$, we obtain each element in $(d_{1}, \dots, d_{|\mathbf{n}|})  \in \mathbb{B}_{\mathbf{n}}$ with $d_{1}=r_{1}, \dots, d_{\ell} =r_{\ell}$ exactly $r+1-\ell$ times. So, \eqref{eq6} implies that
\begin{align}  \label{eq18}
|\mathbb{A}_{\mathbf{n}, \ell}| & = \frac{r+1-\ell}{ | \mathbf{n}|-\ell} \# \{ (d_{1}, \dots, d_{|\mathbf{n}|}) \in \mathbb{B}_{\mathbf{n}}: d_{1}=r_{1}, \dots, d_{\ell} = r_{\ell} \} = \frac{r+1-\ell}{ | \mathbf{n}|-\ell} |\mathbb{B}_{\tilde{\mathbf{n}},r+1-\ell}| \nonumber \\
& = |\mathbb{F}_{\tilde{\mathbf{n}},r+1-\ell}| = (r + 1 -\ell)\frac{|\mathbf{n}|}{|\mathbf{n}| -\ell} \frac{\prod_{i \geq 0}(n(i))_{a(i)}}{(|\mathbf{n}|)_{\ell}} |\mathbb{T}_{\mathbf{n}}|.
\end{align}
\noindent Therefore, our claim follows from \eqref{eq18} by noticing that the left-hand side of \eqref{eq15} is equal to $\frac{|\mathbb{A}_{\mathbf{n}, \ell}|}{ |\mathbb{T}_{\mathbf{n}}|}$. 
\end{proof}

\section{Proof of Theorem \ref{TheoLocalLimit}} \label{ProofMain}

In this section, we prove Theorem \ref{TheoLocalLimit}. The main ingredient is the following result that shows the convergence of the degree distribution of vertices in $\mathcal{T}_{\mathbf{n}_{\kk}}$, as $\kk \rightarrow \infty$.

\begin{lemma} \label{lemma3}
Let $(\mathbf{n}_{\kappa})_{\kk\ge1}$ be degree statistics that satisfy Condition \ref{Condition1}, and let $\mathcal{T}_{\mathbf{n}_{\kappa}} \sim {\rm Unif}(\mathbb{T}_{\mathbf{n}_{\kappa}})$. Let $T \in \mathbb{T}$ have size $\ell \coloneqq |T|$, and let $v_{1}, \dots, v_{\ell}$ be its vertices in depth-first order. Suppose that $r_{1}, \dots, r_{\ell} \in \mathbb{N}_{0}$ such that $r_{i} \geq d_{T}(v_{i})$ for each $i =1, \dots, \ell$.
\begin{enumerate}[label=\upshape(\roman*)]
\item \label{Part1b} 
Then, as $\kappa \rightarrow \infty$,
\begin{align} \label{eq25}
\mathbb{P}(d_{\mathcal{T}_{\mathbf{n}_{\kappa}}}(v_{1})=r_{1}, \dots, d_{\mathcal{T}_{\mathbf{n}_{\kappa}}}(v_{\ell})=r_{\ell}) \rightarrow \left(\sum_{i=1}^{\ell} r_{i} + 1 -\ell  \right) \prod_{i =1}^{\ell} p_{r_{i}}.
\end{align}

\item \label{Part2b} 
Suppose that, for some fixed $j \in \{ 1, \dots, \ell\}$, $r_{j} = K \in \mathbb{N}$ such that $K > \max_{i \neq j} r_{i}$. Then, as $\kappa \rightarrow \infty$,
\begin{align} \label{eq26}
\mathbb{P}(d_{\mathcal{T}_{\mathbf{n}_{\kappa}}}(v_{i})=r_{i}, \, \text{for} \, i \neq j, d_{\mathcal{T}_{\mathbf{n}_{\kappa}}}(v_{j}) \geq K) \rightarrow \left( 1 + O \left(\frac{1}{K} \right) \right) \left(1 - \sum_{k<K} kp_{k}  \right) \prod_{\substack{i=1 \\ i \neq j}}^{\ell} p_{r_{i}},
\end{align}
where the term $O(1/K)$ is bounded in absolute value by $|c|/K$, with $c \coloneqq \sum_{\substack{i=1 \\ i \neq j}}^{\ell} r_{i} + 1 - \ell$.
\end{enumerate}
\end{lemma}

\begin{proof}
By Condition \ref{Condition1}, we can and will assume that $\kappa$ is large enough such that $|\mathbf{n}_{\kappa}| > \ell$.  We first note that for every $i \geq 0$ and $q \in \mathbb{N}_{0}$, by \eqref{pin},
\begin{align} 
\frac{(n_{\kappa}(i))_{q}}{|\mathbf{n}_{\kappa}|^{q}} = \prod_{s=0}^{q-1} \left( p_{i}(\mathbf{n}_{\kappa}) - \frac{s}{|\mathbf{n}_{\kappa}|} \right).
\end{align}
Then, by Condition~\ref{Condition1}, 
\begin{align} \label{eq29}
\frac{(n_{\kappa}(i))_{q}}{|\mathbf{n}_{\kappa}|^{q}} \rightarrow p_{i}^{q}, \quad \text{as} \quad \kappa \rightarrow \infty.
\end{align}
Similarly, for every fixed $q \in \mathbb{N}_{0}$,
\begin{align} \label{eq20}
\frac{(|\mathbf{n}_{\kappa}|)_{q}}{|\mathbf{n}_{\kappa}|^{q}} \rightarrow 1, \quad \text{as} \quad \kappa \rightarrow \infty. 
\end{align}

We prove \ref{Part1b}. Let $a(i)$, $i \in \mathbb{N}_{0}$, be as in Lemma~\ref{lemma2}, and recall that $\ell = \sum_{i \geq 0} a(i)$. By \eqref{eq15} (with $\mathbf{n} = \mathbf{n}_{\kappa}$),
\begin{align}
\mathbb{P}(d_{\mathcal{T}_{\mathbf{n}_{\kappa}}}(v_{1})=r_{1}, \dots, d_{\mathcal{T}_{\mathbf{n}_{\kappa}}}(v_{\ell})=r_{\ell}) = \left(\sum_{i=1}^{\ell} r_{i} + 1 -\ell \right)\frac{|\mathbf{n}_{\kappa}|}{|\mathbf{n}_{\kappa}| -\ell} \frac{|\mathbf{n}_{\kappa}|^{\ell}}{(|\mathbf{n}_{\kappa}|)_{\ell}} \prod_{i \geq 0} \frac{(n_{\kappa}(i))_{a(i)}}{|\mathbf{n}_{\kappa}|^{a(i)}}.
\end{align}
Note that only finitely many factors in the last product differ from $1$. Then \eqref{eq25} follows from Condition~\ref{Condition1}, \eqref{eq29}, and \eqref{eq20} by taking the limit as $\kappa \rightarrow \infty$ and noting that 
\begin{align}
\left( \sum_{i=1}^{\ell} r_{i} + 1 -\ell \right) \prod_{i \geq 0} p_{i}^{a(i)} = \left(\sum_{i=1}^{\ell} r_{i} + 1 -\ell \right) \prod_{i=1}^{\ell} p_{r_{i}}.
\end{align}

Next, we prove \ref{Part2b}. Let $a^{\prime}(i) \coloneqq \# \{ 1 \leq m \leq \ell: m \neq j, r_{m} = i\}$ for $i \in \mathbb{N}_{0}$, so that $\sum_{i \geq 0} a^{\prime}(i) = \ell - 1$. Fix $k \geq K$ and apply Lemma~\ref{lemma2} with $r_{j}$ replaced by $k$ (this is allowed, since $k \geq K = r_{j} \geq d_{T}(v_{j})$). Since $k \geq K > \max_{i \neq j} r_{i}$, observe that $a(k) = 1$, $a(i) = a^{\prime}(i)$ for $i \neq k$, and $a^{\prime}(k) = 0$. Thus, since $(n_{\kappa}(k))_{1} = n_{\kappa}(k) = |\mathbf{n}_{\kappa}| p_{k}(\mathbf{n}_{\kappa})$, \eqref{eq15} gives the exact identity
\begin{align} \label{eq27}
\mathbb{P}(d_{\mathcal{T}_{\mathbf{n}_{\kappa}}}(v_{i})=r_{i} \text{ for } i \neq j,\, d_{\mathcal{T}_{\mathbf{n}_{\kappa}}}(v_{j}) = k) = \left(k + \sum_{\substack{i=1 \\ i \neq j}}^{\ell}r_{i} + 1 - \ell \right) p_{k}(\mathbf{n}_{\kappa}) g(\kappa),
\end{align}
where
\begin{align}
g(\kappa) \coloneqq \frac{|\mathbf{n}_{\kappa}|}{|\mathbf{n}_{\kappa}| -\ell} \frac{|\mathbf{n}_{\kappa}|^{\ell}}{(|\mathbf{n}_{\kappa}|)_{\ell}} \prod_{i \geq 0} \frac{(n_{\kappa}(i))_{a^{\prime}(i)}}{|\mathbf{n}_{\kappa}|^{a^{\prime}(i)}}
\end{align}
does not depend on $k$. Note also that, for all $k \geq K$, 
\begin{align} 
k + \sum_{\substack{i=1 \\ i \neq j}}^{\ell} r_{i} + 1 - \ell \geq \sum_{i=1}^{\ell} d_{T}(v_{i})  + 1 - \ell \geq 0. 
\end{align}
Recall that $\sum_{k \geq 0} p_{k}(\mathbf{n}_{\kappa}) = 1$ and that, by \eqref{eq2}, $\sum_{k \geq 0} k p_{k}(\mathbf{n}_{\kappa}) = 1 - 1/|\mathbf{n}_{\kappa}|$. Thus, summing \eqref{eq27} over $k \geq K$ (only finitely many terms are nonzero), we obtain
\begin{align} \label{eq28}
\mathbb{P}(d_{\mathcal{T}_{\mathbf{n}_{\kappa}}}(v_{i})=r_{i} \text{ for } i \neq j,\, d_{\mathcal{T}_{\mathbf{n}_{\kappa}}}(v_{j}) \geq K) &= g(\kappa) \left( \frac{|\mathbf{n}_{\kappa}| - 1}{|\mathbf{n}_{\kappa}|} - \sum_{k < K} k p_{k}(\mathbf{n}_{\kappa}) + c \left(1 - \sum_{k < K} p_{k}(\mathbf{n}_{\kappa}) \right) \right),
\end{align}
where recall that $c =\sum_{\substack{i=1 \\ i \neq j}}^{\ell} r_{i} + 1 - \ell$.  On the one hand, by \eqref{eq29}, \eqref{eq20}, and Condition~\ref{Condition1}, 
\begin{align} \label{eq21}
g(\kappa) \rightarrow \prod_{i \geq 0} p_{i}^{a^{\prime}(i)} = \prod_{\substack{i=1 \\ i \neq j}}^{\ell} p_{r_{i}}, \quad \text{as} \quad \kappa \rightarrow \infty. 
\end{align}
On the other hand, 
\begin{align} \label{eq22}
\frac{|\mathbf{n}_{\kappa}| - 1}{|\mathbf{n}_{\kappa}|} - \sum_{k < K} k p_{k}(\mathbf{n}_{\kappa}) + c \left(1 - \sum_{k < K} p_{k}(\mathbf{n}_{\kappa}) \right) \rightarrow 1 - \sum_{k < K} k p_{k} + c \sum_{k \geq K} p_{k}, \quad \text{as} \quad \kappa \rightarrow \infty. 
\end{align}
Therefore, combining \eqref{eq28}, \eqref{eq21}, and \eqref{eq22} yields
\begin{align} \label{eq24}
\mathbb{P}(d_{\mathcal{T}_{\mathbf{n}_{\kappa}}}(v_{i})=r_{i} \text{ for } i \neq j,\, d_{\mathcal{T}_{\mathbf{n}_{\kappa}}}(v_{j}) \geq K) \rightarrow \left( 1 - \sum_{k < K} k p_{k} + c \sum_{k \geq K} p_{k} \right) \prod_{\substack{i=1 \\ i \neq j}}^{\ell} p_{r_{i}}, \quad \text{as} \quad \kappa \rightarrow \infty. 
\end{align}
Since $\sum_{k \geq 0} k p_{k} \leq 1$ (recall the comment right after Condition~\ref{Condition1}), we have
\begin{align}
K \sum_{k \geq K} p_{k} \leq \sum_{k \geq K} k p_{k} \leq 1 - \sum_{k < K} k p_{k},
\end{align}
so that 
\begin{align}
|c| \sum_{k \geq K} p_{k} \leq \frac{|c|}{K} \left( 1 - \sum_{k < K} k p_{k} \right).
\end{align}
Hence
\begin{align}
\left( 1 - \frac{|c|}{K} \right) \left( 1 - \sum_{k < K} k p_{k} \right) \leq 1 - \sum_{k < K} k p_{k} + c \sum_{k \geq K} p_{k} \leq \left( 1 + \frac{|c|}{K} \right) \left( 1 - \sum_{k < K} k p_{k} \right).
\end{align}
This together with \eqref{eq24} shows \eqref{eq26}, where the term $O(1/K)$ is bounded in absolute value by $|c|/K$. 
\end{proof}

\begin{proof}[Proof of Theorem \ref{TheoLocalLimit}]

The proof follows the lines of the proof of \cite[Theorem 7.1]{Svante2012}, mutatis mutandis. Recall that $\mathbb{T}_{\infty}$ denotes the set of all (possibly infinite) plane rooted trees; see \cite[Section 6]{Svante2012}. As discussed there, $\mathbb{T}_{\infty}$ is a compact metric space; therefore, any sequence of random trees in $\mathbb{T}_{\infty}$ is tight and possesses a convergent subsequence (see, e.g., \cite[Section 6]{Billingsley1968}). In particular, this holds for $\mathcal{T}_{\mathbf{n}_{\kappa}}$. Following \cite{Svante2012}, it is enough to show that $\mathcal{T}_{\mathbf{p}}^{\infty}$ has the same distribution as, say, $\bar{\mathcal{T}}$, where  $\bar{\mathcal{T}}$ is the limiting random tree in distribution of $\mathcal{T}_{\mathbf{n}_{\kappa}}$ along some subsequence. That is, it is sufficient to establish the identity \cite[(16.1)]{Svante2012}. (Note that in that context, $\hat{\mathcal{T}}$ corresponds exactly to $\mathcal{T}_{\mathbf{p}}^{\infty}$.)

To that end, one considers three cases, as in \cite{Svante2012}. Specifically, for \cite[Case (a) of the proof of Theorem 7.1]{Svante2012}, one uses Lemma \ref{lemma3} \ref{Part1b} to deduce \cite[(16.2)]{Svante2012} and follows the original argument thereafter. Similarly, for \cite[Case (b) of the proof of Theorem 7.1]{Svante2012}, Lemma \ref{lemma3} \ref{Part2b} is used to deduce \cite[(16.6)]{Svante2012}, while \cite[Case (c) of the proof of Theorem 7.1]{Svante2012} follows exactly as in \cite{Svante2012}. (Note that the probability distribution $\mathbf{p}=(p_{i})_{i \geq 0}$ in Condition \ref{Condition1} corresponds to $(\pi_{i})_{i \geq 0}$ in \cite[Theorem 7.1]{Svante2012}.)
\end{proof}


\providecommand{\bysame}{\leavevmode\hbox to3em{\hrulefill}\thinspace}
\providecommand{\MR}{\relax\ifhmode\unskip\space\fi MR }
\providecommand{\MRhref}[2]{%
  \href{http://www.ams.org/mathscinet-getitem?mr=#1}{#2}
}
\providecommand{\href}[2]{#2}

\end{document}